\documentclass[11pt,a4paper,oneside]{article}
\usepackage[T1]{fontenc}
\usepackage{lmodern}
\usepackage[margin=25mm,top=25mm,bottom=25mm,headheight=15pt,headsep=17pt]{geometry}
\usepackage{amsmath,amssymb,amsthm}
\usepackage{microtype,fancyhdr}

\renewenvironment{abstract}
  {\begin{quote}\small\noindent\textbf{Abstract:}\enspace\ignorespaces}
  {\par\end{quote}}
\newcommand{\keywords}[1]{\par\noindent\textbf{Keywords:} #1\par}
\newcommand{\pacs}[2][MSC 2020]{\par\smallskip\noindent\textbf{#1:} #2\par}

\newtheorem{theorem}{Theorem}[section]

\newtheorem{lemma}[theorem]{Lemma}
\newtheorem{proposition}[theorem]{Proposition}
\theoremstyle{remark}
\newtheorem{remark}[theorem]{Remark}
\numberwithin{equation}{section}

\newcommand{\T}{\mathbb T}
\newcommand{\Z}{\mathbb Z}
\newcommand{\R}{\mathbb R}
\newcommand{\C}{\mathbb C}
\newcommand{\ind}{\mathbf 1}
\newcommand{\dd}{\,\mathrm d}
\newcommand{\ii}{\mathrm i}
\newcommand{\av}{\mathbb E}
\newcommand{\pc}{p_d}
\newcommand{\norm}[1]{\lVert #1\rVert}
\newcommand{\calP}{\mathcal P}
\newcommand{\calB}{\mathcal B}
\newcommand{\calL}{\mathcal L}
\DeclareMathOperator{\supp}{supp}

\title{\bfseries Sharp endpoint Strichartz estimates on the torus\\[4pt]
from a single subcritical estimate}
\newcommand{\AuthorOne}{Longben Wei}
\author{\AuthorOne}
\date{}

\begin{document}

\maketitle

\begin{abstract}
For the free Schr\"odinger equation on the standard $d$-dimensional
torus, we show that a lossless Strichartz estimate at any one
exponent $2<q<p_d=2+4/d$ implies the sharp endpoint estimate
with loss $(\log(2+N))^{1/p_d}$ for frequencies in $[-N,N]^d$.
In fact, it suffices to bound the $L^1$ norm of each normalized
wave from below. The quantitative bound uses only data in the same frequency box.
Hahn--Banach duality represents the wave as the projection of a
bounded polynomial onto the integer paraboloid. Summing estimates
for projections modulo primes gives the critical moment, while
averaging the projections before squaring gives a uniform weak
$L^{p_d}$ estimate above a logarithmic threshold. Applying the
criterion to the subcritical estimates of Deng, Fan, Guo, Guo
and Luo in dimension one and of Yang in higher dimensions yields
the optimal order of the endpoint constant in every dimension.
\end{abstract}

\begin{quote}
\small
\keywords{Periodic Strichartz estimates, Discrete Fourier restriction,
Integer paraboloid, Weak-type estimates}

\pacs[Mathematics Subject Classification (2020)]{Primary 42B37, Secondary 35Q41, 42B05}
\end{quote}

\section{Introduction}\label{sec:intro}

\subsection{From a single subcritical estimate to the sharp endpoint estimate}
Let $\T=\R/\Z$ carry probability Haar measure and write
$e(s)=\exp(2\pi\ii s)$. For a finitely supported complex sequence
$a=(a_k)_{k\in\Z^d}$ define
\begin{equation}\label{eq:wave}
 Ua(x,t)=\sum_{k\in\Z^d}a_k e(k\cdot x+|k|^2t),
 \qquad (x,t)\in\T^d\times\T .
\end{equation}
Here $|k|$ is the Euclidean norm. Given
$f(x)=\sum_k a_k e(k\cdot x)$, the wave $u=Ua$ solves the free
Schr\"odinger equation
\[
  2\pi\ii\partial_t u-\Delta u=0,\qquad u(x,0)=f(x),
  \qquad \Delta=\sum_{j=1}^d\partial_{x_j}^2 .
\]
It is periodic in time with period one. In particular,
$\norm{Ua}_2=\norm f_2=\norm a_{\ell^2}$ by Parseval's identity.

For integers $d,N\ge1$ put
\[
 \pc=2+\frac4d,\qquad \calL_N=\log(2+N),\qquad
 \Lambda_N=[-N,N]^d\cap\Z^d .
\]
For $2\le r<\infty$, denote the optimal constant at scale $N$ by
\[
 K_r(N)=\sup_{\substack{\supp a\subset\Lambda_N\\
                        \norm a_{\ell^2}=1}}
                    \norm{Ua}_{L^r(\T^{d+1})}.
\]

The discrete restriction problem for the integer paraboloid
goes back to Bourgain~\cite{Bou}. In the subcritical range,
Bourgain~\cite[\S3, (3.2)]{Bou} conjectured that
\begin{equation}\label{eq:bourgain-conjecture}
 \sup_{N\ge1}K_q(N)<\infty,
 \qquad 2<q<2+\frac4d.
\end{equation}
At the critical exponent $\pc$, a uniform estimate is no
longer possible. In dimension one, Bourgain
\cite[Remark~2, p.~118, (2.45)--(2.51)]{Bou} established
a logarithmic lower bound by studying quadratic exponential
sums near rational points. His construction extends naturally
to arbitrary dimensions, as we recall in
Section~\ref{sec:lower}. On the other hand, the $\ell^2$
decoupling theorem of Bourgain and Demeter
\cite[\S2.2]{BD} yields an upper bound with an arbitrarily
small power loss. More precisely, we have
\begin{equation}\label{eq:endpoint-known}
 \calL_N^{1/\pc}
 \lesssim_d K_{\pc}(N)
 \lesssim_{d,\varepsilon} N^\varepsilon
\end{equation}
for every $\varepsilon>0$.

Our main result reveals a connection between these two
problems. We show that the validity of
\eqref{eq:bourgain-conjecture} at any single exponent
$q>2$, however close to $2$, already determines the optimal
growth rate of the critical restriction constant.

\begin{theorem}\label{thm:transfer}
Let $d\ge1$ and $2<q<\pc$. Suppose that
\begin{equation}\label{eq:input}
 \sup_{N\ge1}K_q(N)\le C_q.
\end{equation}
Then for every $N\ge1$ and $\supp a\subset\Lambda_N$,
\begin{equation}\label{eq:transfer}
 \norm{Ua}_{\pc}
 \lesssim_d C_q^{q/(q-2)}
 \calL_N^{1/\pc}\norm a_{\ell^2}.
\end{equation}
The exponent $1/\pc$ of the logarithm is optimal.
\end{theorem}

The proof uses \eqref{eq:input} only to obtain a lower bound
for $\norm{Ub}_1$. To state the quantitative form, put
\[
 A(M)=\sup_{\substack{0\ne b\\\supp b\subset\Lambda_M}}
                   \frac{\norm b_{\ell^2}}{\norm{Ub}_1}.
\]
This constant is finite for each $M$ by finite dimensionality
and injectivity of $U$. We prove, for every $N\ge1$,
\begin{equation}\label{eq:finite}
 K_{\pc}(N)
 \lesssim_d A(N)\calL_N^{1/\pc}
 \le K_q(N)^{q/(q-2)}\calL_N^{1/\pc}.
\end{equation}
Thus the input and the conclusion concern the same frequency
box. In particular, a uniform lower bound on the $L^1$ norms
of normalized waves suffices for the sharp endpoint bound.
What is perhaps surprising is that such a weak form of
nonconcentration already determines the optimal growth rate
of the critical restriction constant for the integer paraboloid. This observation naturally raises a more general question:
\begin{quote}
\emph{To what extent can a weak form of nonconcentration
for Fourier extension operators associated with a given
surface determine the optimal growth rate of the corresponding
discrete restriction constant at the critical exponent?}
\end{quote}

\subsection{The sharp endpoint estimate and a weak-type
estimate for high level sets}
As an application of Theorem~\ref{thm:transfer}, we resolve
the sharp endpoint Strichartz conjecture formulated by
Deng, Fan, Guo, Guo and Luo~\cite[(1.17)]{DFGGL} in
dimensions $d\ge3$.

In dimension two, Herr and Kwak~\cite[Theorem~1.1]{HK}
proved a stronger estimate in which the logarithmic loss
depends only on the cardinality of the Fourier support.
More recently, Deng et al.~\cite{DFGGL} established the
one-dimensional case by proving a uniform weak $L^6$
estimate. The following theorem settles the remaining cases of this conjecture and provides a unified proof for frequency boxes in all dimensions.

\begin{theorem}\label{thm:main}
For every $d,N\ge1$ and every $a$ supported in $\Lambda_N$,
\begin{equation}\label{eq:main}
 \int_{\T^{d+1}}|Ua|^{\pc}\dd x\dd t
       \lesssim_d\calL_N\norm a_{\ell^2}^{\pc}.
\end{equation}
For $a^{(N)}=N^{-d/2}\ind_{\{1,\ldots,N\}^d}$ one has
$\norm{a^{(N)}}_{\ell^2}=1$ and
\begin{equation}\label{eq:lower}
 \int_{\T^{d+1}}|Ua^{(N)}|^{\pc}\dd x\dd t\gtrsim_d\calL_N .
\end{equation}
In particular, $K_{\pc}(N)\asymp_d\calL_N^{1/\pc}$.
\end{theorem}

We apply Theorem~\ref{thm:transfer} using the subcritical estimates of Deng et al.~\cite{DFGGL} and Yang~\cite{Yang}. The same order holds for the usual evolution on a fixed unit interval. Indeed, $e^{\ii s\Delta}f(x)=Ua(x,-2\pi s)$, and an interval of length $2\pi$ contains six full periods and is covered by seven. Thus
\[
 \norm{e^{\ii s\Delta}f}_{L^{\pc}([0,1]\times\T^d)}
        \asymp_d \norm{Ua}_{L^{\pc}(\T^{d+1})}.
\]

Deng et al.~\cite{DFGGL} proved the one-dimensional case
of the endpoint conjecture by establishing a uniform
weak-type estimate at the critical exponent $p_1=6$.
It is therefore natural to ask whether the corresponding
estimate
\[
 \norm{Ua}_{L^{\pc,\infty}(\T^{d+1})}
 \lesssim_d \norm a_{\ell^2}
\]
holds in higher dimensions, uniformly in the Fourier support.
Towards this question, we establish the following uniform
weak-type estimate for high level sets in arbitrary dimensions.

\begin{theorem}\label{thm:weak}
Let $\supp a\subset\Lambda_N$, $\norm a_{\ell^2}=1$ and $u=Ua$.
For $\lambda\ge C_d A(N)\calL_N^{d/2}$ we have
\begin{equation}\label{eq:weak-scale}
 \lambda^{\pc}|\{|u|>\lambda\}|
 \le\lambda^{\pc-2}\int_{\{|u|>\lambda\}}|u|^2\dd z
 \lesssim_d A(N)^{\pc}.
\end{equation}
In particular, there are dimensional constants $C'_d,C''_d$
such that, for every $\lambda\ge C'_d\calL_N^{d/2}$,
\begin{equation}\label{eq:weak}
 \lambda^{\pc}|\{|u|>\lambda\}|
 \le\lambda^{\pc-2}\int_{\{|u|>\lambda\}}|u|^2\dd z
 \le C''_d .
\end{equation}
\end{theorem}

\begin{remark}
It is worth pointing out that removing the logarithmic
threshold in Theorem~\ref{thm:weak} would have significant
consequences. Indeed, a uniform weak-type estimate at the
critical exponent would imply Bourgain's conjecture
\eqref{eq:bourgain-conjecture} throughout the entire
subcritical range by interpolation with Parseval's identity, see Deng et al.~\cite{DFGGL}.
Moreover, the high-level weak-type estimate established
in Theorem~\ref{thm:weak}, combined with a uniform
subcritical Strichartz estimate at the exponent
$q=2+2/d$, already suffices to recover the sharp endpoint
estimate \eqref{eq:main}. We give this alternative proof
in Remark~\ref{rem:alternative}.
\end{remark}

\subsection{Idea of the proof}
Apart from the recent advances of Deng et al.~\cite{DFGGL}
and Yang~\cite{Yang} on uniform subcritical Strichartz
estimates, the arguments in this paper are essentially
elementary. In particular, the proof of the transfer
principle in Theorem~\ref{thm:transfer} relies only on
classical tools from harmonic analysis, functional analysis
and elementary number theory.

One of the key ideas in our argument is to exploit Fourier
analysis on finite abelian groups and then transfer the
resulting estimates to the torus. A similar idea also
appears in the recent work of Lewko~\cite{Lewko} on the
$\Lambda(4)$ constant of the squares.\footnote{Lewko
also discloses the use of OpenAI's ChatGPT in the
development of his work.}
We believe that the underlying idea of this approach
can be traced back at least to the work of
Cowling~\cite[\S4]{Cowling} on the extension of Fourier
multipliers by periodicity.

Another key idea is to exploit the nonconcentration of
periodic Schr\"odinger waves implied by a uniform
subcritical Strichartz estimate. Indeed, a lossless
estimate at any single exponent $q>2$ yields a uniform
$L^1$ lower bound
\[
 \norm{Ub}_1\gtrsim\norm b_{\ell^2}.
\]
By the Hahn--Banach theorem and a suitable Fourier cutoff,
this allows us to represent each normalized wave $u=Ua$
as the Fourier projection of a uniformly bounded
trigonometric polynomial $V$ onto the integer paraboloid,
namely
\[
 u=P_{\calP}V,\qquad \norm V_\infty\le B.
\]

Motivated by Lewko's use of primes for squares~\cite{Lewko},
we relax the equality $\tau=|\xi|^2$ to the congruence
$\tau\equiv|\xi|^2\pmod\ell$. The resulting projection
takes the form $P_\ell V=u+R_\ell$. By transferring the
problem to finite abelian groups, quadratic Gauss sums
and Schur's test yield
\[
 \int_{\{|P_\ell V|>2B\ell^{d/4}\}}
 |P_\ell V|^2\dd z\lesssim\frac{B^2}{\ell}.
\]

The crucial observation is that the weight $\log\ell$
plays two complementary roles. In frequency space,
the fundamental theorem of arithmetic gives a weighted
almost orthogonality estimate
\[
 \sum_\ell(\log\ell)\norm{R_\ell}_2^2
 \lesssim_d B^2\calL_N.
\]
In physical space, the prime number theorem gives
\[
 \sum_{\ell<(|u(z)|/(4B))^{4/d}}\log\ell
 \asymp_d\left(\frac{|u(z)|}{B}\right)^{4/d}
\]
whenever $|u(z)|/B$ is sufficiently large. Integrating
against $|u(z)|^2$ recovers precisely the critical moment
of order $2+4/d$. 

Finally, averaging the errors $R_\ell$ over primes
before taking the second moment yields an improved
error estimate, leading to the uniform weak-type
estimate for high level sets.

The paper is organized as follows. Section~\ref{sec:prelim}
collects the preliminary results from Fourier analysis on
finite abelian groups and elementary number theory.
In Section~\ref{sec:moment}, we prove the transfer principle
in Theorem~\ref{thm:transfer}, establish its sharpness via
Bourgain's example, and deduce Theorem~\ref{thm:main} from
the subcritical estimates of Deng et al.~\cite{DFGGL} and
Yang~\cite{Yang}. Finally, Section~\ref{sec:high} is devoted to the proof of Theorem~\ref{thm:weak} and concludes with an alternative proof of the sharp endpoint upper bound \eqref{eq:main}.

\section{Preliminaries}\label{sec:prelim}

We shall need Fourier analysis on finite abelian groups and
several estimates for sums over primes. We collect these tools
here, together with a counting estimate for the reduced fractions
that occur in the lower bound.

\subsection{Fourier projection onto the finite paraboloid}
For an odd integer $m\ge3$, write $G_m=(\Z/m\Z)^d$ and
$H_m=G_m\times(\Z/m\Z)$. We use normalized counting measure on
these groups. For a function $h:H_m\to\C$, we denote its expectation
with respect to the normalized counting measure $\mu_m$ by
\[
 \av_{w\in H_m}h(w)
 :=\int_{H_m}h(w)\dd\mu_m(w)
 =\frac1{m^{d+1}}\sum_{w\in H_m}h(w).
\]
We recall the Fourier transform and Fourier inversion formula
on finite abelian groups (see, for instance, Stein and
Shakarchi~\cite[Chapter~7, \S2]{SS}).

Identifying $H_m$ with its dual group, we define the Fourier
transform of a function $h:H_m\to\C$ by
\[
 \widehat h(k,\sigma)
 :=\av_{(y,s)\in H_m}h(y,s)
 e\left(-\frac{k\cdot y+\sigma s}{m}\right),
 \qquad (k,\sigma)\in H_m.
\]
The Fourier inversion formula then reads
\[
 h(y,s)
 =\sum_{(k,\sigma)\in H_m}\widehat h(k,\sigma)
 e\left(\frac{k\cdot y+\sigma s}{m}\right),
 \qquad (y,s)\in H_m.
\]
Moreover, Parseval's identity gives
\[
 \av_{(y,s)\in H_m}|h(y,s)|^2
 =\sum_{(k,\sigma)\in H_m}|\widehat h(k,\sigma)|^2.
\]

Let $Q_m$ be the orthogonal Fourier projection onto the paraboloid
in $H_m$, defined by
\[
 \widehat{Q_mh}(k,\sigma)
 =\ind_{\{\sigma=|k|^2\}}\widehat h(k,\sigma),
 \qquad (k,\sigma)\in H_m,
\]
where the equality in the indicator is understood modulo $m$.
By Fourier inversion, $Q_m$ is a convolution operator
\[
 (Q_mh)(w)
 =\av_{w'\in H_m}K_m(w-w')h(w'),
\]
whose convolution kernel is given by
\[
\begin{aligned}
 K_m(y,s)
 &=\sum_{(k,\sigma)\in H_m}
 \ind_{\{\sigma=|k|^2\}}
 e\left(\frac{k\cdot y+\sigma s}{m}\right)\\
 &=\sum_{k\in G_m}
 e\left(\frac{k\cdot y+s|k|^2}{m}\right),
 \qquad (y,s)\in H_m.
\end{aligned}
\]
The expression is independent of the choice of
representatives. We allow odd composite moduli because the lower
bound in Section~\ref{sec:lower} uses rational times with all
odd denominators up to $\sqrt N$.

The following lemma is a standard consequence of the
classical evaluation of quadratic Gauss sums
(see, for instance, \cite{BEW}). Since we only need
the modulus of the kernel, we include a short proof
based on character orthogonality.

\begin{lemma}[Modulus of quadratic Gauss sums]\label{lem:gauss}
We have $K_m(y,0)=m^d\ind_{\{y=0\}}$. If $\gcd(s,m)=1$, then
$|K_m(y,s)|=m^{d/2}$ for every $y\in G_m$.
\end{lemma}
\begin{proof}
The first identity follows immediately from character
orthogonality. To prove the second assertion, suppose that
$\gcd(s,m)=1$. Expanding the square of the modulus and
making the change of variables $h=j-k$, we obtain
\[
\begin{aligned}
 |K_m(y,s)|^2
 &=\sum_{j,k\in G_m}
 e\left(\frac{(j-k)\cdot y+s(|j|^2-|k|^2)}{m}\right)\\
 &=\sum_{h,k\in G_m}
 e\left(\frac{h\cdot y+s(|k+h|^2-|k|^2)}{m}\right).
\end{aligned}
\]
Since
\[
 |k+h|^2-|k|^2=2k\cdot h+|h|^2,
\]
the quadratic terms in $k$ cancel, and hence
\[
\begin{aligned}
 |K_m(y,s)|^2
 &=\sum_{h\in G_m}\sum_{k\in G_m}
 e\left(\frac{h\cdot y+s|h|^2+2sk\cdot h}{m}\right)\\
 &=\sum_{h\in G_m}\sum_{k\in G_m}
 \left[
 e\left(\frac{h\cdot y+s|h|^2}{m}\right)
 e\left(\frac{2sk\cdot h}{m}\right)
 \right]\\
 &=\sum_{h\in G_m}
 \left[
 e\left(\frac{h\cdot y+s|h|^2}{m}\right)
 \sum_{k\in G_m}
 e\left(\frac{2sk\cdot h}{m}\right)
 \right].
\end{aligned}
\]
By character orthogonality,
\[
 \sum_{k\in G_m}
 e\left(\frac{2sk\cdot h}{m}\right)
 =
 \begin{cases}
 m^d, & \text{if } 2sh=0 \text{ in } G_m,\\
 0,   & \text{otherwise}.
 \end{cases}
\]
Since $m$ is odd and $\gcd(s,m)=1$, we have
$\gcd(2s,m)=1$. Thus $2s$ is invertible modulo $m$, and
consequently $2sh=0$ in $G_m$ if and only if $h=0$.
It follows that
\[
 |K_m(y,s)|^2=m^d,
\]
which proves the desired identity.
\end{proof}

We next describe how $Q_\ell$ acts on the restriction of a
trigonometric polynomial to a finite orbit in the torus.
Throughout, $\ell$ denotes an odd prime. 
For a trigonometric polynomial $F$ on $\T^{d+1}$
and a fixed $z=(x,t)\in\T^{d+1}$, put
\[
 F_z(w)=F(z+w/\ell),\qquad w=(y,s)\in H_\ell.
\]
Since the point $z+w/\ell$ is well defined on the torus,
this defines a function $F_z$ on the finite group $H_\ell$.

Expanding $F$ into its Fourier series, we obtain
\[
 F_z(w)=\sum_{(\xi,\tau)\in\Z^{d+1}}
 \widehat F(\xi,\tau)e(\xi\cdot x+\tau t)
 e\left(\frac{\xi\cdot y+\tau s}{\ell}\right).
\]
By the definition of the Fourier projection $Q_\ell$,
we have
\begin{equation}\label{eq:finite-restriction}
 (Q_\ell F_z)(w)
 =\sum_{\substack{(\xi,\tau)\in\Z^{d+1}\\
                  \tau\equiv|\xi|^2\pmod\ell}}
 \widehat F(\xi,\tau)e(\xi\cdot x+\tau t)
 e\left(\frac{\xi\cdot y+\tau s}{\ell}\right).
\end{equation} 
If several frequencies of $F$ give the same character on $H_\ell$,
the congruence either holds for all of them or fails for all of
them.

\subsection{Localized Fourier projection estimates}

For a subset $D\subset H_\ell$, write
\[
 \mu_\ell(D)=\frac{\#D}{\ell^{d+1}}
\]
and let $M_D$ denote the position projection on $L^2(H_\ell)$
defined by
\[
 (M_Dh)(w)=\ind_D(w)h(w),\qquad w\in H_\ell.
\]

We now estimate the $L^2$ operator norm of the composition
$M_DQ_\ell$ of the position projection $M_D$ and the Fourier
projection $Q_\ell$. Since $Q_\ell$ is an orthogonal projection,
we have
\[
 \norm{M_DQ_\ell}_{2\to2}^2
 =\sup_{\substack{g\in\operatorname{Ran}Q_\ell\\g\ne0}}
 \frac{\displaystyle\int_D|g|^2\dd\mu_\ell}
      {\displaystyle\int_{H_\ell}|g|^2\dd\mu_\ell}.
\]
Thus an upper bound for this operator norm quantifies the
extent to which a function whose Fourier support lies on
the paraboloid modulo $\ell$ can concentrate on $D$.
The following lemma provides such a bound in terms of
$\ell$ and $\mu_\ell(D)$.

\begin{lemma}\label{lem:schur}
For every subset $D\subset H_\ell$, we have
\begin{equation}\label{eq:schur}
 \norm{M_DQ_\ell}_{2\to2}^2
 \le \ell^{-1}+\ell^{d/2}\mu_\ell(D).
\end{equation}
\end{lemma}
\begin{proof}
Since $Q_\ell$ and $M_D$ are orthogonal projections,
we have $Q_\ell=Q_\ell^*=Q_\ell^2$ and $M_D=M_D^*$.
Consequently, by the $TT^*$ argument,
\[
\begin{aligned}
 \norm{M_DQ_\ell}_{2\to2}^2=\norm{(M_DQ_\ell)(M_DQ_\ell)^*}_{2\to2}=\norm{M_DQ_\ell Q_\ell^*M_D}_{2\to2}=\norm{M_DQ_\ell M_D}_{2\to2}.
\end{aligned}
\]
By the convolution representation of $Q_\ell$, we have
\[
 (M_DQ_\ell M_Dh)(w)
 =\av_{w'\in H_\ell}k_D(w,w')h(w'),
\]
where
\[
 k_D(w,w')=\ind_D(w)K_\ell(w-w')\ind_D(w').
\]

We first estimate the normalized row sums of the absolute
values of the kernel. Write $w=(y,s)$ and $w'=(y',s')$.
Since $\ell$ is an odd prime, $s-s'$ is invertible modulo
$\ell$ whenever $s\ne s'$. Thus Lemma~\ref{lem:gauss} gives
\[
 |K_\ell(w-w')|
 =|K_\ell(y-y',s-s')|
 =
 \begin{cases}
 \ell^d,     & \text{if } w=w',\\
 0,          & \text{if } s=s' \text{ and } y\ne y',\\
 \ell^{d/2}, & \text{if } s\ne s'.
 \end{cases}
\]
For each fixed $w\in H_\ell$, the diagonal term contributes
at most $\ell^d/\ell^{d+1}=\ell^{-1}$ to the normalized
row sum. Moreover, since $k_D(w,w')$ vanishes whenever
$w'\notin D$, there are at most $\#D$ nonzero off-diagonal
terms, each of modulus at most $\ell^{d/2}$. Hence
\[
\begin{aligned}
 \av_{w'\in H_\ell}|k_D(w,w')|
 &=\frac{1}{\ell^{d+1}}
 \left(
 |k_D(w,w)|
 +\sum_{\substack{w'\in H_\ell\\w'\ne w}}
 |k_D(w,w')|
 \right)\\
 &\le\frac{1}{\ell^{d+1}}
 \left(\ell^d+\ell^{d/2}\#D\right)=\ell^{-1}+\ell^{d/2}\mu_\ell(D).
\end{aligned}
\]
On the other hand, since
$K_\ell(-w)=\overline{K_\ell(w)}$, we have
 $|k_D(w,w')|=|k_D(w',w)|$.
Therefore, the same estimate holds for the normalized
column sums, namely
\[
 \sup_{w'\in H_\ell}
 \av_{w\in H_\ell}|k_D(w,w')|
 \le\ell^{-1}+\ell^{d/2}\mu_\ell(D).
\]
Applying Schur's test, we conclude that
\[
 \norm{M_DQ_\ell}_{2\to2}^2
 =\norm{M_DQ_\ell M_D}_{2\to2}
 \le\ell^{-1}+\ell^{d/2}\mu_\ell(D),
\]
as desired.
\end{proof}
\subsection{Prime sums and Euler's totient function}
We next record some standard consequences of the prime
number theorem that will be used in the proofs of
Theorems~\ref{thm:transfer} and~\ref{thm:weak}.

\begin{lemma}[Prime number estimates]\label{lem:chebyshev}
Let
\[
 \vartheta(Y)=\sum_{\ell\le Y}\log\ell,
\]
where, as above, the sum is over odd primes only.
There is an absolute $Y_0\ge 6$ such that for $Y\ge Y_0$,
\begin{equation}\label{eq:theta}
 \vartheta(Y)\asymp Y,\qquad
 \sum_{Y/2<\ell\le Y}\log\ell\asymp Y.
\end{equation}
Moreover, for every $Y\ge1$,
\begin{equation}\label{eq:mertens}
 \sum_{\ell\le Y}\frac{\log\ell}{\ell}
 \lesssim\log(2+Y).
\end{equation}
\end{lemma}

\begin{proof}
Omitting the prime $2$ changes the usual Chebyshev function by
at most $\log 2$. Thus the prime number theorem (see, for instance,
\cite{HW}) gives
\[
 \vartheta(Y)=Y+o(Y),\qquad Y\to\infty.
\]
Consequently,
\[
 \sum_{Y/2<\ell\le Y}\log\ell
 =\vartheta(Y)-\vartheta(Y/2)
 =\frac{Y}{2}+o(Y),
\]
which proves \eqref{eq:theta}.
For $Y\ge2$, Abel's summation formula yields
\[
 \begin{aligned}
 \sum_{\ell\le Y}\frac{\log\ell}{\ell}
 &=\frac{\vartheta(Y)}{Y}
   +\int_2^Y\frac{\vartheta(t)}{t^2}\,dt\\
 &\lesssim 1+\int_2^Y\frac{dt}{t}
 \lesssim\log(2+Y).
 \end{aligned}
\]
The case $1\le Y<2$ is trivial.
\end{proof}

For the lower bound, we need to count reduced fractions
with odd denominators. Recall that Euler's totient
function is defined by the formula (see \cite[\S5.5]{HW})
\[
 \varphi(m):=\#\{1\le b\le m:\gcd(b,m)=1\}.
\]
In particular, for each odd integer $m\ge3$, there are
exactly $\varphi(m)$ reduced fractions in $(0,1)$ with
denominator $m$. We shall use the following estimate.

\begin{lemma}\label{lem:totient}
For all sufficiently large $X$,
\begin{equation}\label{eq:totient}
 \sum_{\substack{3\le m\le X\\m\ {\rm odd}}}
    \frac{\varphi(m)}{m^2}\gtrsim\log X .
\end{equation}
\end{lemma}
\begin{proof}
By Hardy and Wright~\cite[Theorem~330]{HW},
\[
 \sum_{m\le X}\varphi(m)=\frac{3}{\pi^2}X^2+O(X\log X).
\]
Writing $F(t)=\sum_{m\le t}\varphi(m)$ and applying Abel's
summation formula once again, we obtain
\[
 \sum_{m\le X}\frac{\varphi(m)}{m^2}
 =\frac{F(X)}{X^2}+2\int_1^X\frac{F(t)}{t^3}\dd t
 =\frac6{\pi^2}\log X+O(1),
\]
since $\int_2^\infty t^{-2}\log t\,\dd t<\infty$.
Since $\varphi(2m)\le2\varphi(m)$,
\[
 \sum_{\substack{m\le X\\m\ {\rm even}}}\frac{\varphi(m)}{m^2}
 \le\frac12\sum_{k\le X/2}\frac{\varphi(k)}{k^2}
 \le\frac12\sum_{k\le X}\frac{\varphi(k)}{k^2}.
\]
Subtracting the even terms and omitting $m=1$ proves
\eqref{eq:totient}.
\end{proof}

\section{Proof of Theorem~\ref{thm:transfer}}\label{sec:moment}

We first prove the quantitative estimate \eqref{eq:finite}.
The proof has three ingredients, namely a bounded extension, a
tail bound for one prime, and a sum over all relevant primes.
The final subsection gives the example showing sharpness.

\subsection{A bounded extension from the integer paraboloid}
\label{sec:extension}

A lossless estimate at any exponent $q>2$ prevents the $L^2$
mass of normalized waves from concentrating on sets of arbitrarily
small measure. Indeed, for a measurable set $E\subset\T^{d+1}$,
H\"older's inequality gives
\[
  \int_E|Ub|^2\dd z\le |E|^{1-2/q}\norm{Ub}_q^2.
\]
We use the following consequence, keeping the scale explicit.
All unqualified function norms and integrals are on $\T^{d+1}$
with probability Haar measure.

\begin{lemma}\label{lem:l1}
For every $M\ge1$ and $2<q<\infty$,
\begin{equation}\label{eq:l1}
 1\le A(M)\le K_q(M)^{q/(q-2)} .
\end{equation}
\end{lemma}
\begin{proof}
The lower bound follows from $\norm{Ub}_1\le\norm{Ub}_2
=\norm b_{\ell^2}$. For the other inequality set
$\theta=(q-2)/(2(q-1))$, so $1/2=\theta+(1-\theta)/q$.
For nonzero $b$ supported in $\Lambda_M$, Parseval's
identity and H\"older's inequality give
\[
 \norm b_{\ell^2}=\norm{Ub}_2
 \le \norm{Ub}_1^\theta\norm{Ub}_q^{1-\theta}
 \le \norm{Ub}_1^\theta
       \big(K_q(M)\norm b_{\ell^2}\big)^{1-\theta}.
\]
Divide by $\norm b_{\ell^2}^{1-\theta}$ and take the power
$1/\theta$. Since $(1-\theta)/\theta=q/(q-2)$, taking the
supremum over $b$ proves \eqref{eq:l1}.
\end{proof}

Write $\calP=\{(k,|k|^2):k\in\Z^d\}$ and use the convention
\[
 \widehat F(\xi,\tau)=\int_{\T^{d+1}} F(x,t)
           e(-\xi\cdot x-\tau t)\dd x\dd t .
\]
For unit data the supremum norm of $Ua$ can be as large as
$(2N+1)^{d/2}$. We allow additional frequencies off $\calP$ to
reduce the supremum norm while keeping every coefficient on
$\calP$ unchanged. The lower bound
$\norm{Ub}_1\ge A(2N)^{-1}\norm b_{\ell^2}$ for waves in
$\Lambda_{2N}$ is sufficient for this construction.

\begin{lemma}[Bounded extension]\label{lem:extension}
Let $\norm a_{\ell^2}=1$ and $\supp a\subset\Lambda_N$. There
is a trigonometric polynomial $V$ on $\T^{d+1}$ satisfying
\begin{align}
 \norm V_\infty &\le B:=3^{d+1}A(2N),\label{eq:bounded}\\
 \widehat V(k,|k|^2)&=a_k\qquad(k\in\Z^d),\label{eq:trace}\\
 \supp\widehat V &\subset\calB_N:=
 \{(\xi,\tau)\in\Z^{d+1}:|\xi|_\infty\le2N,\ |\tau|\le2dN^2\}.
 \label{eq:band}
\end{align}
Here $|\xi|_\infty=\max_j|\xi_j|$.
\end{lemma}
\begin{proof}
On the subspace $\{Ub:\supp b\subset\Lambda_{2N}\}$ of $L^1$
define the linear functional
\[
                    \Lambda(Ub)=\sum_k b_k\overline{a_k}.
\]
Orthogonality determines $b$ uniquely from $Ub$. By
Cauchy--Schwarz and the definition of $A(2N)$,
\[
      |\Lambda(Ub)|\le\norm b_{\ell^2}
                         \le A(2N)\norm{Ub}_1 .
\]
Extend $\Lambda$ to $L^1$ by the complex Hahn--Banach theorem.
Duality gives a function $G\in L^\infty$ with
$\norm G_\infty\le A(2N)$ and $\Lambda(Ub)=\int Ub\,\overline G$.
Testing on the individual characters gives
\begin{equation}\label{eq:localtrace}
           \widehat G(k,|k|^2)=a_k\qquad(k\in\Lambda_{2N}).
\end{equation}
This prescribes zeros on $\Lambda_{2N}\setminus\Lambda_N$.
We do not prescribe any coefficients of $G$ beyond this larger box.

For a positive integer $M$ put
\[
 F_M(s)=\frac1M\left|\sum_{j=0}^{M-1}e(js)\right|^2,
 \qquad W_M=2F_{2M}-F_M .
\]
The Fej\'er kernel $F_M$ is nonnegative of integral one and has
Fourier coefficients $(1-|j|/M)_+$. Thus $\norm{W_M}_1\le3$,
$\widehat W_M(j)=1$ for $|j|\le M$ and $\widehat W_M(j)=0$
for $|j|\ge2M$. Define
\[
 W(x,t)=W_{dN^2}(t)\prod_{j=1}^d W_N(x_j),\qquad V=W*G .
\]
Young's inequality gives $\norm V_\infty\le3^{d+1}A(2N)$,
and the Fourier support of $W$ gives \eqref{eq:band}.
For $k\in\Lambda_N$ we have $|k|^2\le dN^2$, so
$\widehat W(k,|k|^2)=1$. For $k\in\Lambda_{2N}\setminus\Lambda_N$
the coefficient of $G$ vanishes by \eqref{eq:localtrace}.
For $k\notin\Lambda_{2N}$ a spatial factor of $\widehat W$
vanishes. These three cases prove \eqref{eq:trace} on the
entire paraboloid.
\end{proof}

The cutoff in Lemma~\ref{lem:extension} required information at
scale $2N$. We now reduce this to the original scale $N$.

\begin{lemma}\label{lem:scales}
For every integer $N\ge1$ we have $A(2N)\le 5^d A(N)$.
\end{lemma}
\begin{proof}
Let $\supp b\subset\Lambda_{2N}$. For
$v\in N\{-2,-1,0,1,2\}^d$ define
\[
 b^{(v)}_k=b_k\prod_{j=1}^d\left(1-\frac{|k_j-v_j|}{N}\right)_+ .
\]
On each interval between consecutive multiples of $N$, the two
linear weights centered at its endpoints add up to one. Taking
products gives $b=\sum_v b^{(v)}$. For each fixed $t$, the wave
$Ub^{(v)}$ is the spatial convolution of $Ub$ with
$e(v\cdot x)\prod_{j=1}^d F_N(x_j)$. This kernel has $L^1$
norm one, so $\norm{Ub^{(v)}}_1\le\norm{Ub}_1$.

Set $c_k=b^{(v)}_{k+v}$, so $\supp c\subset\Lambda_N$. Since
\[
 Ub^{(v)}(x,t)=e(v\cdot x+|v|^2t)\,Uc(x+2tv,t),
\]
translation invariance in $x$ gives $\norm{Uc}_1=\norm{Ub^{(v)}}_1$.
Consequently
\[
 \norm b_{\ell^2}\le\sum_v\norm{b^{(v)}}_{\ell^2}
 \le A(N)\sum_v\norm{Ub^{(v)}}_1
 \le 5^d A(N)\norm{Ub}_1 .
\]
Taking the supremum over nonzero $b$ proves the claim.
\end{proof}

\subsection{Projection onto the paraboloid modulo a prime}
\label{sec:projection}

For the upper bound we assume that $\norm a_{\ell^2}=1$ and
$\supp a\subset[-N,N]^d$. Write $u=Ua$ and take $V$ as in
Lemma~\ref{lem:extension}, so that $\norm V_2\le\norm V_\infty
\le B$ and $B\ge1$. Since the Fourier coefficients of $V$ and
$u$ agree on $\calP$, we have $u=P_{\calP}V$, where
\[
 \widehat{P_{\calP}F}(\xi,\tau)
 =\ind_{\{\tau=|\xi|^2\}}\widehat F(\xi,\tau).
\]

The quantity $L(\xi,\tau):=\tau-|\xi|^2$ is integer-valued
on $\Z^{d+1}$. We relax the equality $L(\xi,\tau)=0$ to a
congruence modulo an odd prime $\ell$. This gives access to
the finite group estimates of Section~\ref{sec:prelim}, while
the prime divisors of $L(\xi,\tau)$ determine which extra
frequencies enter the projection.

For a trigonometric polynomial $F$ on $\T^{d+1}$, define
\begin{equation}\label{eq:projection}
 P_\ell F(x,t)
 =\sum_{\substack{(\xi,\tau)\in\Z^{d+1}\\
                  \tau\equiv|\xi|^2\pmod\ell}}
 \widehat F(\xi,\tau)e(\xi\cdot x+\tau t).
\end{equation}
Thus $P_\ell V$ contains every mode of $u$ and possibly
additional modes off $\calP$. The following estimate uses
only the bound $\norm V_\infty\le B$.

\begin{proposition}[Second moment above a fixed height]
\label{prop:orbit}
For every odd prime $\ell$, we have
\begin{equation}\label{eq:orbit-tail}
 \int_{\{|P_\ell V|>2B\ell^{d/4}\}}|P_\ell V|^2\dd z
 \le \frac{4B^2}{3\ell}.
\end{equation}
\end{proposition}

\begin{proof}
We first establish the desired estimate on each finite
orbit and then recover the estimate on the whole torus
by translation invariance.

Fix $z=(x,t)\in\T^{d+1}$ and define
\[
 V_z(w)=V(z+w/\ell),\qquad w\in H_\ell.
\]
Comparing \eqref{eq:finite-restriction} with
\eqref{eq:projection}, we obtain
\begin{equation}\label{eq:orbit}
 (P_\ell V)(z+w/\ell)=(Q_\ell V_z)(w),
 \qquad w\in H_\ell.
\end{equation}

For $\lambda>0$, consider the level set
\[
 D_z(\lambda)
 =\{w\in H_\ell:|Q_\ell V_z(w)|>\lambda\}
\]
and the corresponding second moment
\[
\begin{aligned}
 E_z(\lambda)
 :=\int_{D_z(\lambda)}|Q_\ell V_z(w)|^2\dd\mu_\ell(w)=\av_{w\in H_\ell}
 \ind_{D_z(\lambda)}(w)|Q_\ell V_z(w)|^2=\norm{M_{D_z(\lambda)}Q_\ell V_z}_{L^2(H_\ell)}^2.
\end{aligned}
\]
Since $\mu_\ell$ is a probability measure and
$\norm V_\infty\le B$, we have
\[
 \norm{V_z}_{L^2(H_\ell)}^2
 =\av_{w\in H_\ell}|V(z+w/\ell)|^2
 \le\norm V_\infty^2\le B^2.
\]
Applying Lemma~\ref{lem:schur}, we obtain
\begin{equation}\label{eq:orbit-energy}
\begin{aligned}
 E_z(\lambda)
 \le \norm{M_{D_z(\lambda)}Q_\ell}_{2\to2}^2
       \norm{V_z}_{L^2(H_\ell)}^2\le B^2\left(\frac1\ell
       +\ell^{d/2}\mu_\ell(D_z(\lambda))\right).
\end{aligned}
\end{equation}

On the other hand, by the definition of $D_z(\lambda)$,
\[
\begin{aligned}
 E_z(\lambda)
 =\int_{D_z(\lambda)}|Q_\ell V_z(w)|^2\dd\mu_\ell(w)\ge\lambda^2\mu_\ell(D_z(\lambda)).
\end{aligned}
\]
Substituting this bound into \eqref{eq:orbit-energy}
gives
\[
 E_z(\lambda)
 \le\frac{B^2}{\ell}
 +\frac{B^2\ell^{d/2}}{\lambda^2}E_z(\lambda).
\]
To absorb the second term on the right-hand side,
it suffices to choose $\lambda>B\ell^{d/4}$.
In particular, taking
\[
 \lambda=2B\ell^{d/4},
\]
we obtain
\[
 E_z(2B\ell^{d/4})
 \le\frac{B^2}{\ell}
 +\frac14 E_z(2B\ell^{d/4}),
\]
and hence
\begin{equation}\label{eq:finite-orbit-tail}
 E_z(2B\ell^{d/4})\le\frac{4B^2}{3\ell}
 \qquad\text{for every }z\in\T^{d+1}.
\end{equation}

It remains to pass from the finite orbits to the whole
torus. To this end, put
\[
 \Phi(z)
 :=|P_\ell V(z)|^2
 \ind_{\{|P_\ell V(z)|>2B\ell^{d/4}\}}.
\]
By \eqref{eq:orbit}, the second moment on each finite
orbit can be written as
\[
 E_z(2B\ell^{d/4})
 =\av_{w\in H_\ell}\Phi(z+w/\ell).
\]
Integrating in $z$ and using the translation invariance
of the Haar measure on $\T^{d+1}$, we obtain
\[
\begin{aligned}
 \int_{\T^{d+1}}E_z(2B\ell^{d/4})\dd z
 &=\int_{\T^{d+1}}
   \av_{w\in H_\ell}\Phi(z+w/\ell)\dd z\\
 &=\av_{w\in H_\ell}
   \int_{\T^{d+1}}\Phi(z+w/\ell)\dd z\\
 &=\av_{w\in H_\ell}
   \int_{\T^{d+1}}\Phi(z)\dd z\\
 &=\int_{\T^{d+1}}\Phi(z)\dd z.
\end{aligned}
\]
Consequently, by \eqref{eq:finite-orbit-tail} and the
normalization of the Haar measure,
\[
\begin{aligned}
 \int_{\{|P_\ell V|>2B\ell^{d/4}\}}|P_\ell V|^2\dd z=\int_{\T^{d+1}}\Phi(z)\dd z=\int_{\T^{d+1}}E_z(2B\ell^{d/4})\dd z\le\frac{4B^2}{3\ell}.
\end{aligned}
\]
This completes the proof.
\end{proof}

\subsection{Tail estimates and proof of the upper bound in Theorem~\ref{thm:transfer}}\label{sec:tails}

We now transfer Proposition~\ref{prop:orbit} to $u$. For $h>0$ put
\[
 T_u(h)=\int_{\{|u|>h\}}|u|^2\dd z .
\]
Every point of $\calP$ satisfies the congruence in
\eqref{eq:projection} for every $\ell$. Thus
\[
 P_\ell V=u+R_\ell ,
\]
where $R_\ell$ contains precisely the Fourier modes of $V$ for
which $L(\xi,\tau)$ is a nonzero multiple of $\ell$.

Fix an odd prime $\ell$.
Put $D_\ell=\{z:|u(z)|>4B\ell^{d/4}\}$. On the
part of $D_\ell$ where $|u|\le2|R_\ell|$, the contribution
to $T_u(4B\ell^{d/4})$ is at most $4\norm{R_\ell}_2^2$.
On the rest of $D_\ell$,
\[
 |P_\ell V|\ge |u|-|R_\ell|>|u|/2>2B\ell^{d/4}.
\]
There we may bound $|u|^2$ by $4|P_\ell V|^2$ and enlarge the
domain of integration to the level set in \eqref{eq:orbit-tail}.
It follows that
\begin{align}
 T_u(4B\ell^{d/4})
 &\le4\norm{R_\ell}_2^2+
   4\int_{\{|P_\ell V|>2B\ell^{d/4}\}}|P_\ell V|^2\dd z
   \notag\\
 &\le4\norm{R_\ell}_2^2+\frac{16B^2}{3\ell}.
 \label{eq:oneprime}
\end{align}

To sum \eqref{eq:oneprime} with weights $\log\ell$, we need
to control the total contribution of $R_\ell$. By
\eqref{eq:trace} and \eqref{eq:projection},
\begin{equation}\label{eq:remainder}
 \widehat R_\ell(\xi,\tau)
 =\ind_{\{L(\xi,\tau)\ne0\}}\ind_{\{\ell\mid L(\xi,\tau)\}}
     \widehat V(\xi,\tau).
\end{equation}
Recall that for every $(\xi,\tau)\in\calB_N$, we have
$|\xi|_\infty\le2N$ and $|\tau|\le2dN^2$. Consequently,
\begin{equation}\label{eq:defect}
 |L(\xi,\tau)|
 =\big|\tau-|\xi|^2\big|
 \le|\tau|+|\xi|^2
 \le2dN^2+d(2N)^2
 =6dN^2.
\end{equation}
We now exploit the arithmetic structure of the errors $R_\ell$
to estimate the weighted sum of their squared $L^2$ norms over
all odd primes $\ell$.

\begin{lemma}\label{lem:error}
We have
\begin{equation}\label{eq:divisor}
 \sum_{\ell}(\log\ell)\norm{R_\ell}_2^2
 \le\log(6dN^2)\norm V_2^2
 \lesssim_d B^2\calL_N .
\end{equation}
\end{lemma}
\begin{proof}
By the fundamental theorem of arithmetic, every nonzero
integer $h$ admits a prime factorization
\[
 |h|=2^{a_0}\ell_1^{a_1}\cdots\ell_k^{a_k},
\]
where $\ell_1,\ldots,\ell_k$ are distinct odd primes,
$a_0\ge0$ and $a_j\ge1$ for $1\le j\le k$.
Consequently,
\[
 \prod_{\ell\mid h}\ell
 =\ell_1\cdots\ell_k
 \le |h|.
\]
Taking logarithms on both sides gives
\begin{equation}\label{eq:product}
 \sum_{\ell\mid h}\log\ell\le\log|h|
 \qquad(h\ne0).
\end{equation}
This also explains our choice of $\log\ell$ as the weight
in the summation over primes, since it converts the
multiplicative structure of the prime divisors into an
additive bound.
The exclusion of $L=0$ in \eqref{eq:remainder} is essential
here, since every prime divides zero.

By Parseval's identity and \eqref{eq:remainder}, for each
odd prime $\ell$ we have
\[
 \norm{R_\ell}_2^2
 =\sum_{(\xi,\tau)\in\Z^{d+1}}
    |\widehat R_\ell(\xi,\tau)|^2
 =\sum_{\substack{(\xi,\tau)\in\calB_N\\L(\xi,\tau)\ne0}}
    \ind_{\{\ell\mid L(\xi,\tau)\}}
    |\widehat V(\xi,\tau)|^2.
\]
Multiplying by $\log\ell$, summing over all odd primes
and interchanging the order of summation, we obtain
\begin{align*}
 \sum_\ell(\log\ell)\norm{R_\ell}_2^2
 &=\sum_\ell(\log\ell)
   \left[
   \sum_{\substack{(\xi,\tau)\in\calB_N\\L(\xi,\tau)\ne0}}
   \ind_{\{\ell\mid L(\xi,\tau)\}}
   |\widehat V(\xi,\tau)|^2
   \right]\\
 &=\sum_{\substack{(\xi,\tau)\in\calB_N\\L(\xi,\tau)\ne0}}
   |\widehat V(\xi,\tau)|^2
   \left[
   \sum_\ell(\log\ell)
   \ind_{\{\ell\mid L(\xi,\tau)\}}
   \right]\\
 &=\sum_{\substack{(\xi,\tau)\in\calB_N\\L(\xi,\tau)\ne0}}
   |\widehat V(\xi,\tau)|^2
   \left[
   \sum_{\ell\mid L(\xi,\tau)}\log\ell
   \right].
\end{align*}
The interchange of summation is justified by Tonelli's
theorem, since all summands are nonnegative.
In fact, only finitely many terms are nonzero.

By \eqref{eq:product} and \eqref{eq:defect}, for each
$(\xi,\tau)\in\calB_N$ with $L(\xi,\tau)\ne0$, we have
\[
 \sum_{\ell\mid L(\xi,\tau)}\log\ell
 \le\log|L(\xi,\tau)|
 \le\log(6dN^2).
\]
Consequently, another application of Parseval's identity gives
\begin{align*}
 \sum_\ell(\log\ell)\norm{R_\ell}_2^2\le\log(6dN^2)
   \sum_{(\xi,\tau)\in\calB_N}
   |\widehat V(\xi,\tau)|^2=\log(6dN^2)\norm V_2^2\lesssim_d B^2\calL_N,
\end{align*}
which proves \eqref{eq:divisor}.
\end{proof}

We can now sum over the relevant primes. By Cauchy--Schwarz,
$\norm u_\infty\le(2N+1)^{d/2}\norm a_{\ell^2}=(2N+1)^{d/2}$.
Since $B\ge1$, we have
\[
 X(z):=\left(\frac{|u(z)|}{4B}\right)^{4/d}
 \le (2N+1)^2\le9N^2 .
\]
In particular $D_\ell$ is empty for $\ell>9N^2$. Multiplying
\eqref{eq:oneprime} by $\log\ell$ and using Lemmas~\ref{lem:error}
and~\ref{lem:chebyshev}, we obtain
\begin{equation}\label{eq:sum-tail}
 \sum_{\ell\le9N^2}(\log\ell)T_u(4B\ell^{d/4})
 \le 4\sum_\ell(\log\ell)\norm{R_\ell}_2^2
    +\frac{16B^2}{3}\sum_{\ell\le9N^2}\frac{\log\ell}{\ell}
    \lesssim_d B^2\calL_N .
\end{equation}
Thus both the projection errors and the tails of the projections contribute at most one logarithm. We are now ready to prove the upper bound in Theorem~\ref{thm:transfer}.

\begin{proof}[Proof of the upper bound in Theorem~\ref{thm:transfer}]
To recover the critical moment from \eqref{eq:sum-tail}, observe that
$z\in D_\ell$ if and only if $\ell<X(z)$. Interchanging the
finite sum and the integral therefore gives
\begin{equation}\label{eq:count-levels}
 \sum_{\ell\le9N^2}(\log\ell)T_u(4B\ell^{d/4})
 =\int |u(z)|^2\left(\sum_{\ell<X(z)}\log\ell\right)\dd z .
\end{equation}
If $X(z)\ge2Y_0$, the inner sum is at least
$\vartheta(X(z)/2)\gtrsim X(z)$ by \eqref{eq:theta}. The use
of $X(z)/2$ takes care of the strict inequality even when
$X(z)$ is prime. On $\{X<2Y_0\}$ we use $\norm u_2=1$.
Combining the two regions with \eqref{eq:sum-tail} and
\eqref{eq:count-levels} yields
\[
 \int |u|^2 X\dd z
 \lesssim 2Y_0\norm u_2^2+
    \sum_{\ell\le9N^2}(\log\ell)T_u(4B\ell^{d/4})
 \lesssim_d B^2\calL_N .
\]
Finally, $\pc-2=4/d$, so
\[
 \int |u|^{\pc}\dd z
 =(4B)^{4/d}\int |u|^2 X\dd z
 \lesssim_d B^{\pc}\calL_N .
\]
Taking the $\pc$-th root gives
$K_{\pc}(N)\lesssim_d B\calL_N^{1/\pc}$. Substituting
$B=3^{d+1}A(2N)$ and using Lemma~\ref{lem:scales} gives
the first inequality of \eqref{eq:finite}. Lemma~\ref{lem:l1}
with $M=N$ gives the second. Under \eqref{eq:input},
$K_q(N)\le C_q$ for all $N$,
so \eqref{eq:transfer} follows by homogeneity, including $a=0$.
\end{proof}

\subsection{The matching lower bound via Bourgain's example}
\label{sec:lower}

For the lower bound, we adapt Bourgain's one-dimensional
example~\cite[Remark~2, (2.45)--(2.51)]{Bou} to arbitrary
dimensions. The key idea is to exploit the concentration
of periodic Schr\"odinger waves near rational points in
space-time.

To make this idea precise, we first establish a translation
identity for rational times with odd denominators, which
allows us to propagate a lower bound near the origin to
neighbourhoods of rational points. The identity holds for
arbitrary finite waves and is independent of the upper
bounds established above.

\begin{lemma}\label{lem:translate}
Let $m\ge3$ be odd and let $b$ be coprime to $m$. For any finite
wave $u=Ua$ and every $z\in\T^{d+1}$,
\begin{equation}\label{eq:translate}
 u(z)=m^{-d}\sum_{r\in G_m}
      \overline{K_m(r,b)}\,u\big(z+(r/m,b/m)\big).
\end{equation}
In particular,
\begin{equation}\label{eq:peaks}
 \sum_{r\in G_m}|u\big(z+(r/m,b/m)\big)|^{\pc}
 \ge m^{-2}|u(z)|^{\pc}.
\end{equation}
\end{lemma}
\begin{proof}
For a spatial frequency $k\in\Z^d$, the multiplier on the right
of \eqref{eq:translate} is
\begin{align*}
 &m^{-d}\sum_{r\in G_m}\overline{K_m(r,b)}
             e\big((k\cdot r+b|k|^2)/m\big)\\
 &\qquad=\sum_{h\in G_m} e\big(b(|k|^2-|h|^2)/m\big)
          \left(m^{-d}\sum_{r\in G_m} e\big((k-h)\cdot r/m\big)\right)
 =1 .
\end{align*}
Only $h\equiv k\pmod m$ survives, and the remaining phase is
one. This proves \eqref{eq:translate}. By Lemma~\ref{lem:gauss},
all the coefficients in \eqref{eq:translate} have modulus
$m^{-d/2}$. Thus
\[
 |u(z)|\le m^{d/2}\left(m^{-d}\sum_{r\in G_m}
               |u\big(z+(r/m,b/m)\big)|^{\pc}\right)^{1/\pc}
\]
by H\"older's inequality for probability measures. Raising to
the power $\pc$ and using $d-d\pc/2=-2$ yields \eqref{eq:peaks}.
\end{proof}

\begin{proof}[Proof of sharpness in Theorem~\ref{thm:transfer}]
Take $a=a^{(N)}$ and $u=Ua$. The support has $N^d$ points and
hence $\norm a_{\ell^2}=1$. For $s\in\T$ let $\norm{s}_{\T}$
denote the distance to the nearest integer. Set $\eta=1/(24d)$
and
\[
 J=\{(x,t)\in\T^{d+1}:\norm{x_j}_{\T}\le\eta/N\ (1\le j\le d),
                      \ \norm t_{\T}\le\eta/N^2\}.
\]
Using representatives near zero, for $z\in J$ and
$k\in\{1,\ldots,N\}^d$ one has
$|k\cdot x+|k|^2t|\le2d\eta\le1/6$. Each character then has
real part at least $1/2$. In particular
\[
 |u(z)|\ge\tfrac12 N^{d/2}\quad(z\in J),\qquad
 |J|=(2\eta)^{d+1}N^{-(d+2)}.
\]
Since $d\pc/2=d+2$, it follows that $\int_J|u|^{\pc}\dd z\gtrsim_d1$.

For every odd $3\le m\le\sqrt N$, use the reduced residues
$1\le b<m$ with $\gcd(b,m)=1$ and all $r\in G_m$. The boxes
\[
 J_{m,b,r}=J+(r/m,b/m)
\]
are pairwise disjoint on the torus. Indeed, two distinct reduced
time fractions $b/m$ and $b'/m'$ have distance on $\T$ at least
$1/(mm')\ge1/N$, which exceeds $2\eta/N^2$. If the time fractions
agree, reducedness forces $m=m'$ and $b=b'$. Distinct spatial
residues then have distance at least $1/m$ in some coordinate,
larger than $2\eta/N$.

Integrating \eqref{eq:peaks} on $J$ now gives, for each $(m,b)$,
\[
 \sum_{r\in G_m}\int_{J_{m,b,r}}|u|^{\pc}\dd z
 \ge m^{-2}\int_J |u|^{\pc}\dd z\gtrsim_d m^{-2}.
\]
There are $\varphi(m)$ choices of $b$. Disjointness and
Lemma~\ref{lem:totient} applied with $X=\sqrt N$ yield, for all
sufficiently large $N$,
\[
 \int_{\T^{d+1}}|u|^{\pc}\dd z
 \gtrsim_d \sum_{\substack{3\le m\le\sqrt N\\m\ {\rm odd}}}
           \frac{\varphi(m)}{m^2}
 \gtrsim\log N .
\]
For the remaining bounded values of $N$, the inequality
$\norm u_{\pc}\ge\norm u_2=1$ supplies \eqref{eq:lower} after
adjusting the constant. Since $K_{\pc}(N)\ge\norm{Ua^{(N)}}_{\pc}$,
no smaller power of $\calL_N$ can hold in \eqref{eq:transfer}
with $C_q$ fixed.
\end{proof}

We now invoke the known subcritical estimates and to prove the Theorem~\ref{thm:main}. To record a
specific exponent that will also be useful in
Remark~\ref{rem:alternative}, set $r_d=2+2/d$. We have
\begin{equation}\label{eq:r}
        \norm{Ub}_{r_d}\le C_d\norm b_{\ell^2}
        \qquad\text{for every finitely supported }b .
\end{equation}
For $d=1$, this follows from Deng et al.\
\cite[Corollary~1.2, (1.3)]{DFGGL}, since $r_1=4<6$.
For $d\ge2$, the range in Yang~\cite[Theorem~1.7,
(1.14)--(1.15)]{Yang} includes $r_d$ on the standard torus.
In particular, by Lemma~\ref{lem:l1},
\begin{equation}\label{eq:uniform-A}
       \sup_{M\ge1} A(M)
       \le \left(\sup_{M\ge1}K_{r_d}(M)\right)^{r_d/(r_d-2)}
       \lesssim_d 1 .
\end{equation}

\begin{proof}[Proof of Theorem~\ref{thm:main}]
Applying Theorem~\ref{thm:transfer} with $q=r_d$ gives
\[
             \norm{Ua}_{\pc}\lesssim_d
                         \calL_N^{1/\pc}\norm a_{\ell^2}
             \qquad(\supp a\subset\Lambda_N).
\]
Raising this to the power $\pc$ proves \eqref{eq:main}.
The example in Section~\ref{sec:lower} gives \eqref{eq:lower}
independently of \eqref{eq:r}. This proves both bounds for
$K_{\pc}(N)$.
\end{proof}

\section{Proof of Theorem~\ref{thm:weak}}\label{sec:high}

We use the notation of Section~\ref{sec:moment}, with
$\norm a_{\ell^2}=1$ and $B=3^{d+1}A(2N)$. To estimate the
tail at one prescribed height, we average the errors $R_\ell$
before squaring. Unlike the sum of squared norms in
\eqref{eq:divisor}, the squared norm of this average contains
the square of the proportion of prime weight contributed by
each nonzero defect $L(\xi,\tau)$.

For $Y\ge Y_0$, with $Y_0$ from Lemma~\ref{lem:chebyshev}, set
\[
 S_Y=\vartheta(Y)-\vartheta(Y/2),\qquad
 \omega_\ell=\frac{\log\ell}{S_Y}\quad(Y/2<\ell\le Y).
\]
By \eqref{eq:theta}, $S_Y\asymp Y$. The weights $\omega_\ell$
are positive and sum to one.

\begin{lemma}\label{lem:average}
The average $\mathcal R_Y=\sum_{Y/2<\ell\le Y}\omega_\ell R_\ell$
satisfies
\begin{equation}\label{eq:avg-error}
 \norm{\mathcal R_Y}_2\lesssim_d B\,\frac{\calL_N}{Y}.
\end{equation}
\end{lemma}
\begin{proof}
By \eqref{eq:remainder}, the multiplier acting on $\widehat V$
is zero when $L(\xi,\tau)=0$. At the other frequencies of
$\calB_N$, its value is
\[
 \frac1{S_Y}
 \sum_{\substack{Y/2<\ell\le Y\\ \ell\mid L(\xi,\tau)}}\log\ell
 \le\frac{\log|L(\xi,\tau)|}{S_Y}
 \lesssim_d\frac{\calL_N}{Y}
\]
by \eqref{eq:product} and \eqref{eq:defect}. Parseval and
$\norm V_2\le B$ give \eqref{eq:avg-error}. In particular the
factor $\calL_N/Y$ is squared when estimating the second moment
of $\mathcal R_Y$.
\end{proof}

\begin{proof}[Proof of Theorem~\ref{thm:weak}]
For each prime in the average write $P_\ell V=V_\ell^{\rm lo}+E_\ell$,
where
\[
 E_\ell=(P_\ell V)\ind_{\{|P_\ell V|>2B\ell^{d/4}\}} .
\]
Proposition~\ref{prop:orbit} gives
\[
 \norm{V_\ell^{\rm lo}}_\infty\le2B Y^{d/4},\qquad
 \norm{E_\ell}_2\le\frac{2B}{\sqrt{3\ell}}
 \le2B\sqrt{2/(3Y)} .
\]
Set
\[
 \overline V_Y^{\rm lo}=\sum_{Y/2<\ell\le Y}\omega_\ell V_\ell^{\rm lo},\qquad
 \overline E_Y=\sum_{Y/2<\ell\le Y}\omega_\ell E_\ell .
\]
The triangle inequality gives $\norm{\overline V_Y^{\rm lo}}_\infty\le2B Y^{d/4}$
and $\norm{\overline E_Y}_2\le 2B\sqrt{2/(3Y)}$.
Averaging $u=P_\ell V-R_\ell$ gives
\[
 u=\overline V_Y^{\rm lo}+\overline E_Y-\mathcal R_Y .
\]
Where $|u|>4B Y^{d/4}$ we have $|u|\le2|\overline E_Y-\mathcal R_Y|$.
It follows from Lemma~\ref{lem:average} that
\begin{equation}\label{eq:two-terms}
 T_u(4B Y^{d/4})\le 8\big(\norm{\overline E_Y}_2^2+
                              \norm{\mathcal R_Y}_2^2\big)
 \lesssim_d B^2\left(\frac1Y+\frac{\calL_N^2}{Y^2}\right).
\end{equation}
For a given $\lambda$ take $Y=(\lambda/(4B))^{4/d}$. If
$\lambda\ge C_d A(N)\calL_N^{d/2}$ with $C_d$ sufficiently large,
then $Y\ge\max\{Y_0,\calL_N^2\}$, since
$B=3^{d+1}A(2N)\lesssim_d A(N)$ by Lemma~\ref{lem:scales}. The second term in parentheses in
\eqref{eq:two-terms} is then at most the first. Consequently
\[
 T_u(\lambda)\lesssim_d B^2Y^{-1}
 =4^{4/d}B^{2+4/d}\lambda^{-4/d}.
\]
Since $\lambda^2|\{|u|>\lambda\}|\le T_u(\lambda)$ and
$\pc-2=4/d$, the bound $B\lesssim_d A(N)$ gives
\eqref{eq:weak-scale}. Finally \eqref{eq:uniform-A} bounds
$A(N)$ independently of $N$, giving \eqref{eq:weak} with
dimensional constants.
\end{proof}

\begin{remark}[A second proof of the critical upper bound]
\label{rem:alternative}
One can recover \eqref{eq:main} from \eqref{eq:weak} by using
the subcritical estimate \eqref{eq:r} again. This argument
uses the specific exponent $r_d=2+2/d$ at low heights.

For unit data set $H=C'_d\calL_N^{d/2}$ with $C'_d\ge1$ as in
Theorem~\ref{thm:weak}. Since $\pc-r_d=2/d$, the contribution
at or below the threshold satisfies
\begin{equation}\label{eq:low}
 \int_{\{|u|\le H\}}|u|^{\pc}\dd z
 \le H^{2/d}\norm u_{r_d}^{r_d}
 \lesssim_d\calL_N .
\end{equation}
Here Parseval alone would give $H^{4/d}$, of order $\calL_N^2$.

Put $m(\lambda)=|\{z:|u(z)|>\lambda\}|$. By Cauchy--Schwarz,
$\norm u_\infty\le (2N+1)^{d/2}=:M$. If $H\ge M$ the set $\{|u|>H\}$ is empty. Otherwise, integrating the identity
$v^{\pc}=H^{\pc}+\int_H^v \pc\lambda^{\pc-1}\dd\lambda$
for $v=|u(z)|>H$ and applying Tonelli's theorem gives
\begin{align}
 \int_{\{|u|>H\}}|u|^{\pc}\dd z
 &=H^{\pc}m(H)+\pc\int_H^M\lambda^{\pc-1}m(\lambda)\dd\lambda
 \notag\\
 &\le C''_d\left(1+\pc\int_H^M\frac{\dd\lambda}{\lambda}\right)
 \lesssim_d\calL_N .\label{eq:high}
\end{align}
In \eqref{eq:high} we used \eqref{eq:weak} at $H$ and throughout $[H,M]$.
Together with \eqref{eq:low}, this proves \eqref{eq:main} for unit data.
Homogeneity gives the general case. The direct proof in
Section~\ref{sec:moment} avoids this second use of a subcritical
estimate. Indeed, at $2<q<r_d$ the same low-height argument
would yield the factor $\calL_N^{d(\pc-q)/2}$, whose exponent
is greater than one. This explains the advantage of summing
the tail estimates directly when only one exponent close to
two is available.
\end{remark}

\medskip
\noindent\textbf{Competing interests.}
The authors have no relevant financial or non-financial
interests to disclose.

\medskip
\noindent\textbf{Data availability.}
Data sharing is not applicable to this article, as no datasets
were generated or analysed during the current study.
\medskip

\noindent\textbf{AI disclosure.}
During the preparation of this manuscript, the authors used
OpenAI's ChatGPT to discuss possible proof strategies,
assist in drafting and checking parts of the mathematical
arguments, organize references, and improve the clarity and
readability of the exposition. The authors have carefully
reviewed and rewritten each proof and take full responsibility
for the mathematical arguments and the final content of the
manuscript.

\bigskip
\noindent
\begin{minipage}{\linewidth}
\small\raggedright
\textbf{\AuthorOne}\\
SCHOOL OF MATHEMATICAL SCIENCES, GUIZHOU NORMAL UNIVERSITY, GUIYANG 550025, P.R. CHINA.\\
\emph{E-mail:} \texttt{longbenwei51@gmail.com}

\end{minipage}


\begin{thebibliography}{99}
\small\setlength{\itemsep}{3pt}
\raggedright

\bibitem{BEW}
B.~C.~Berndt, R.~J.~Evans and K.~S.~Williams,
\emph{Gauss and Jacobi Sums},
Canadian Mathematical Society Series of Monographs
and Advanced Texts,
John Wiley \& Sons, New York, 1998.

\bibitem{Bou}
J.~Bourgain,
\emph{Fourier transform
restriction phenomena for certain lattice subsets and applications
to nonlinear evolution equations. I. Schr\"odinger equations},
Geom. Funct. Anal. \textbf{3} (1993), 107--156.
doi:10.1007/BF01896020.

\bibitem{BD}
J.~Bourgain and C.~Demeter,
\emph{The proof of
the $\ell^2$ decoupling conjecture},
Ann. of Math. (2) \textbf{182} (2015), 351--389.
doi:10.4007/annals.2015.182.1.9.

\bibitem{Cowling}
M.~G.~Cowling,
\emph{Extension of multipliers by periodicity},
Bull. Austral. Math. Soc. \textbf{6} (1972), 263--285.

\bibitem{DFGGL}
Y.~Deng, C.~Fan, S.~Guo, Z.~Guo and Y.~Luo,
\emph{Sharp Strichartz estimates on the one-dimensional torus},
arXiv:2609.18670v2
(2026).

\bibitem{HW}
G.~H.~Hardy and E.~M.~Wright,
\emph{An Introduction to the Theory of Numbers},
4th ed., Clarendon Press, Oxford, 1960.

\bibitem{HK}
S.~Herr and B.~Kwak,
\emph{Strichartz estimates
and global well-posedness of the cubic NLS on $\T^2$},
Forum Math. Pi \textbf{12} (2024), e14.
doi:10.1017/fmp.2024.11.

\bibitem{Lewko}
M.~Lewko,
\emph{The $\Lambda(4)$ constant of the squares},
arXiv:2612.14190v1
(2026).

\bibitem{SS}
E.~M.~Stein and R.~Shakarchi,
\emph{Fourier Analysis: An Introduction},
Princeton Lectures in Analysis, Vol.~1,
Princeton University Press, Princeton, NJ, 2003.

\bibitem{Yang}
K.~Yang,
\emph{Lossless global endpoint Strichartz estimates on waveguides
via subcritical periodic Strichartz estimates},
arXiv:2612.31158v1
(2026).
\end{thebibliography}
\end{document}